\documentclass[pdflatex,sn-mathphys-num]{sn-jnl}

\usepackage{graphicx}%
\usepackage{multirow}%
\usepackage{amsmath,amssymb,amsfonts}%
\usepackage{amsthm}
\usepackage[russian,english]{babel}
\usepackage{comment}
\usepackage{mathrsfs}%
\usepackage[title]{appendix}%
\usepackage{xcolor}%
\usepackage{textcomp}%
\usepackage{booktabs}%
\usepackage{algorithm}%
\usepackage{algorithmicx}%
\usepackage{algpseudocode}%
\usepackage{listings}%
\usepackage{hyperref}
\usepackage{caption}
\theoremstyle{thmstyleone}%

\newtheorem{theorema}{Theorem}

\theoremstyle{thmstyletwo}%

\theoremstyle{thmstylethree}%
\newtheorem{definition}{Definition}%

\begin{document}
	\renewcommand{\tablename}{Table}

\title[Article Title]{On Schwarz-Pick and Bohr inequalities in Bloch classes}


\author*[1,2]{\fnm{Ramis} \sur{Khasianov}}\email{st070255@student.spbu.ru
}

\affil*[1]{\orgdiv{Mathematics and Mechanics Faculty}, \orgname{Saint Petersburg State University}, \orgaddress{\street{ Universitetskii prosp., 28D}, \city{Saint Petersburg}, \postcode{198504}, \state{} \country{Russia}}}

\affil[2]{\orgdiv{ Mathematics and Computer Science Faculty}, \orgname{Saint Petersburg State University}, \orgaddress{\street{Saint-Petersburg, Line~14 (Vasilyevsky Island), 29}, \city{Saint Petersburg}, \postcode{199178}, \state{} \country{Russia}}}


\abstract{In this paper, we obtain asymptotically sharp analogues of the Schwarz--Pick 
	inequality for higher-order derivatives in the weighted Bloch classes 
	$\mathcal{B}_c,$  $c > 0$. As a corollary, we establish a bound 
	for the quantity $|f^{(3)}(z)|(1-|z|^2)^{2+c}$ in the class $\mathcal{B}_c$. 
	To obtain our main results, we prove estimates for the $n$-th Taylor coefficients in terms of the initial coefficient. These coefficient estimates are also
	applied to the Bohr-type inequalities in the Bloch classes. In particular, we 
	obtain the inequalities for the weighted majorant series of the derivative of the
	Bloch function with  fixed initial coefficient. Our results improve upon 
	those proven by K.-J. Wirths, S.~Ponnusamy, and M. K. Reddy in \cite{PRW}.}




\maketitle

\newpage

\selectlanguage{russian}

\section{Introduction}

In this paper, we study Schwarz–Pick inequalities and Bohr inequalities in the Bloch classes. The classical Schwarz–Pick inequality states that if  an analytic function $f$ is bounded by one in the unit disk $\mathbb{D}:=\{z\in \mathbb{C}: |z|<1\}$, then
$$|f^{\prime}(z)|\le \dfrac{1-|f(z)|^2}{1-|z|^2}, \quad z\in \mathbb{D}.$$
We will consider Schwarz–Pick inequalities for higher-order derivatives. Let us  formulate a version of the Schwarz–Pick theorem for higher derivatives of the analytic function bounded in the disk.
\begin{theorema}[S. Ruscheweyh, \cite{Rusch}]\label{Ruscheweyh}
	Let $f$ be an analytic function in $\mathbb{D}$ and $|f(z)|\le 1,$$\:\:z\in \mathbb{D}.$ Then
	\begin{equation}\label{Rusch}
		\bigg|\dfrac{f^{(n)}(z)}{n!}\bigg|\le(1+|z|)^{n-1}\dfrac{1-|f(z)|^2}{(1-|z|^2)^n}, \quad z\in \mathbb{D}.
	\end{equation}
	For $n=1$, equality is attained only for functions of the form $e^{i\phi}\dfrac{z-a}{1-\bar{a}z}, \:a\in\mathbb{D}.$
	
	\vspace{2mm}
	For $n\ge 1$, the constant $(1+|z|)^{n-1}$ is sharp, that is, there is the sequence of functions $f_k$ bounded by $1$ such that 
	$$\dfrac{(1-|z|^2)^n}{1-|f_k(z)|^2}\bigg|\dfrac{f_k^{(n)}(z)}{n!}\bigg|\rightarrow(1+|z|)^{n-1}, \quad k\rightarrow \infty.$$
\end{theorema}

The Schwarz–Pick inequality is closely related to hyperbolic geometry and has a specific geometric meaning. To demonstrate this, let us recall the concepts of hyperbolic density and hyperbolic metric. For the unit disk, we denote $$\lambda_{\mathbb{D}}(z):=\dfrac{1}{1-|z|^2}, \quad z\in \mathbb{D}.$$ This function is chosen such that the metric $$d_{\mathbb{D}}(z_1, z_2) := \inf_{\gamma} \left\{\int_{\gamma} \lambda_{\mathbb{D}}(z) |dz|:\: \gamma \:\:\text{is a curve connecting $z_1$ and $z_2$ in $\mathbb{D}$}\right\}$$ corresponds to hyperbolic geometry in the disk (see, for example, \cite{GMR}). Let $\Omega$ be a hyperbolic domain in $\mathbb{C}$, that is, a domain having at least two boundary points in $\mathbb{C}$. It is known that there exists a covering map $F: \mathbb{D} \rightarrow \Omega$. The concept of hyperbolic density is introduced via the equality
$$\lambda_{\Omega}(w)|dw| = \lambda_{\mathbb{D}}(z)|dz|, \quad w=F(z), z\in \mathbb{D}, w\in \Omega.$$
The concept of the hyperbolic metric in this case is introduced analogously:
$$d_{\Omega}(z_1, z_2) := \inf_{\gamma} \int_{\gamma} \lambda_{\Omega}(z) |dz|,$$
where the infimum is taken over all curves $\gamma$ connecting $z_1$ and $z_2$ in $\Omega$.

The Schwarz–Pick inequality for arbitrary hyperbolic domains $\Omega_1$ and $\Omega_2$ states that if $f: \Omega_1 \to \Omega_2$, then
$$\lambda_{\Omega_2}(w)|dw| \le \lambda_{\Omega_1}(z)|dz|, \quad z \in \Omega_1, \: w=f(z),$$
or, equivalently,
\begin{equation}\label{sets}
	|f^{\prime}(z)| \le \dfrac{\lambda_{\Omega_1}(z)}{\lambda_{\Omega_2}(f(z))}, \quad z \in \Omega_1.
\end{equation}
F. Avkhadiev and K.-J. Wirths posed the following problem related to generalizations of the inequalities \eqref{Rusch} and \eqref{sets}. Let $\Omega, \Pi \subset \mathbb{C}$ be hyperbolic domains, and let $z \in \Omega$. The goal is to find
$$M_n(z, \Omega, \Pi) := \inf_{f: \Omega \to \Pi} \left\{ \mathcal{L} : \left| \frac{f^{(n)}(z)}{n!} \right| \le \mathcal{L}  \frac{\lambda_{\Omega}^n(z)}{\lambda_{\Pi}(f(z))} \right\}$$
and
$$C_n(\Omega, \Pi) := \sup_{z \in \Omega} M_n(z, \Omega, \Pi).$$
For instance, it follows from Theorem \ref{Ruscheweyh} that $$M_n(z, \mathbb{D}, \mathbb{D}) = (1+|z|)^{n-1} \quad \text{and} \quad C_n(\mathbb{D}, \mathbb{D}) = 2^{n-1}.$$
The systematic study of this problem can be found in the book \cite{AvkhWirths}. Let us state two interesting theorems concerning this issue.
\begin{theorema}[F.G. Avkhadiev, K.-J. Wirths, \cite{AWConstr}]
	Let $\Omega$ and $\Pi$ be simply connected hyperbolic domains in $\mathbb{C}.$ Then
	$$C_n(\Omega, \Pi)\le C_n(H_2,H_2)=4^{n-1},$$
	where $H_2=\mathbb{C}\setminus (-\infty, 0].$
\end{theorema}
\begin{theorema}[F. Avkhadiev, K.-J. Wirths, \cite{AW2}] Let 
		\[
	\nabla (1/\lambda_{\Omega}(z)) = -2 (\lambda_{\Omega}(z))^{-1} \frac{\partial \log (\lambda_{\Omega}(z))}{\partial \overline{z}}.
	\]
	For all hyperbolic domains $\Omega, \Pi \subset {\mathbb{C}},$ the equalities
	$$
	C_2(\Omega, \Pi) = C_2(\Pi, \Omega)  = \frac{1}{2} \left( \sup_{z \in \Omega} |\nabla (1/\lambda_{\Omega}(z))| + \sup_{w \in \Pi} |\nabla (1/\lambda_{\Pi}(w))| \right)
	$$
	hold.
\end{theorema}
We will derive asymptotically sharp analogues of the Schwarz–Pick inequality in the Bloch classes $\mathcal{B}_c$ (to be defined later). As $c \to 0$, these yield the Schwarz–Pick inequality for higher-order derivatives, i.e., Theorem \ref{Ruscheweyh}. First, let us recall the definition of the Bloch class and the associated Bloch theorem. 
Let $f$ be an analytic function in the disk $\mathbb{D}$, and let $B_f$ be the supremum of the set of all numbers $r > 0$ such that there exists a domain $\Omega \subset \mathbb{D}$ on which $f$ is univalent and $f(\Omega)$ contains a disk of radius $r$.
\begin{theorema}
The infimum of the values $B_f$, taken over all analytic functions $f$ such that $f'(0) = 1$, is positive.
\end{theorema}
The infimum of the numbers $B_f$ is called the Bloch constant. We denote it by $B$.
\begin{theorema}[L. Ahlfors, H. Grunsky, M. Bonk, A. Solodov, O. Kudryavtseva, \cite{AhlfGr}, \cite{BonkConstant}, \cite{Solod}]
	$$0.4370...= \frac{\sqrt{3}}{4}+0.004 \leq B \leq \sqrt{\frac{\sqrt{3}-1}{2}} \cdot \frac{\Gamma\left(\frac{1}{3}\right) \Gamma\left(\frac{11}{12}\right)}{\Gamma\left(\frac{1}{4}\right)} =0.4718...$$
\end{theorema}
E. Landau showed that the problem of finding the Bloch constant can be sufficiently considered for functions with the property
$$\|f\|_{\mathcal{B}}:=\sup_{z\in \mathbb{D}}(1-|z|^2)|f^{\prime}(z)|\le 1.$$
The functions satisfying this condition are called Bloch functions, and the set of such functions is known as the Bloch class, denoted by $\mathcal{B}$.
Note that all functions bounded by 1 belong to the Bloch class. This follows from the classical Schwarz–Pick inequality, since if $\|f\|_{\infty}\le 1,$ then
$$(1-|z|^2)|f^{\prime}(z)|\le (1-|z|^2)\dfrac{1-|f(z)|^2}{1-|z|^2}\le 1, \quad z\in \mathbb{D}.$$
We will work in more general classes, namely, Bloch-type classes with the weight $(1-|z|^2)^c$, where $c>0.$
\begin{definition}
	Let $c>0.$ The classical weighted Bloch class $\mathcal{B}_c$ is defined as the set of functions analytic in $\mathbb{D}$ that satisfy the condition $$|f^{\prime}(z)|(1-|z|^2)^c\le 1, \quad z\in \mathbb{D}.$$
\end{definition}

Let us state a specific problem concerning the estimation of higher-order derivatives in  Bloch classes. For the case $n=2,$ this problem was posed in \cite{Research}.

\textbf{Problem} 	Let $n\ge 2$ and $c>0.$ We need to find
\begin{equation}\label{Problem}
	A_n(c):=\inf\{A: \: |f^{(n)}(z)|(1-|z|^2)^{n+c-1}\le A,\: z\in \mathbb{D}, \: f\in \mathcal{B}_c \}.
\end{equation}
In \cite{Wirths}, K.-J. Wirths provided a complete solution to this problem. The solution was derived from an analogue of the Schwarz–Pick inequality for the class $\mathcal{B}_c,$ $c>0$, which will be presented in Chapter \ref{sectionSP}.

The article is organized as follows. In Section~\ref{secExtr}, we describe the functions that will be frequently the extremal functions for our problems. Section~\ref{secCoeff} is devoted to estimating the coefficients of functions belonging to the class $\mathcal{B}_c$. In Section~\ref{sectionSP}, we apply these coefficient estimates to derive Schwarz--Pick-type inequalities for higher-order derivatives in the Bloch class. Furthermore, in Section~\ref{secEstim}, these coefficient estimates are applied to the Bohr-type inequalities in the Bloch classes. Section~\ref{seccompute} focuses on calculating specific values for the Bohr radii based on the estimates derived in Sections~\ref{secEstim} and~\ref{secAlt} and comparing these results with those obtained by S.~Ponnusamy, K.-J.~Wirths, and M.~Reddy in~\cite{PRW}.

\vspace{2mm}
\section{Extremal functions}\label{secExtr}

In this section, we describe the functions that will be often  extremal  in our problems.
Let $n\ge 1$ and $c>0.$ Let us denote
$f_n(z)=c_nz^{n+1},$ where $$c_n=\Big(\dfrac{n+2c}{2c}\Big)^c\Big(\dfrac{n+2c}{n}\Big)^{n/2}\dfrac{1}{n+1}.$$

\vspace{2mm}
Let $r_n=\sqrt{\frac{n}{n+2c}}.$ It is easy to check that
$$|f_n^{\prime}(z)|(1-|z|^2)^c=1, \quad |z|=r_n.$$
In our problems we will often need to vary the coefficient $a_1=f^{\prime}(0).$ Obviously, $f_n^{\prime}(0)=0, \: n\in \mathbb{N}.$ Therefore, we will need the following construction.
Let
$$g_a(z)=\dfrac{z-a}{1-\bar{a}z}, \quad a\in \mathbb{D},$$
be a conformal automorphism of the disk. 
Let $$T_af(z):=\int_{0}^{z}f^{\prime}(g_a(\zeta
))(g^{\prime}_a(\zeta))^cd\zeta, \quad c>0.$$
This operator was introduced and studied in the work  \cite{Terada}.
Note that for $c=1,$ $T_af(z)=f(g_a(z))-f(-a).$

Recall that the set $\{z:\: |g_a(z)|=R\}, \: R>0,$ is called the hyperbolic circle (more precisely, the pseudo-hyperbolic circle). It is also an Euclidean circle, but with a different center and radius (for more information on the Lobachevsky geometry model in the disk, see, for example, \cite{GMR}). On the hyperbolic circle $|g_a(z)|=\sqrt{\dfrac{n}{n+2c}}$ we have

\begin{multline*}
	|(T_af_n)^{\prime}(z)|=|f_n^{\prime}(g_a(z))|\cdot |g_a^{\prime}(z)|^c
\\ \\ =|f_n^{\prime}(g_a(z))|\dfrac{(1-|g_a(z)|^2)^c}{(1-|z|^2)^c}=\dfrac{1}{(1-|z|^2)^c}, \quad |g_a(z)|=r_n.
\end{multline*}
Here we used the Schwarz--Pick inequality 
and also the fact that it turns to the equality for conformal automorphisms of the disk.
Thus, for any function $f\in \mathcal{B}_c$, we have the following majorization on the hyperbolic circle:
$$|f^{\prime}(z)|\le |(T_af_n)^{\prime}(z)|, \quad z\in \mathbb{D}: |g_a(z)|=r_n.$$
Let $\phi_1(a) := |(T_a f_1)'(0)| = 2c_1 a(1-a^2)^c$.
Note that
$\phi_1(a) \in [\phi_1(0), \phi_1(r_1)] = [0, 1]$ for $0 \le a \le r_1$.
In his dissertation \cite{BonkDiss}, M.~Bonk showed that for $c=1$, the function $(T_a f_1)'$ is univalent in the disk $|g_a(z)| \le r_1$. For $c>0$, this fact was proved in \cite{Terada}.
M.~Bonk also introduced the following notation.
Let $a_1, r \in [0, 1]$.
$V(0, a_1, r) := \{f'(z) : f \in \mathcal{B}_c, |z|=r, |f'(0)|=a_1\}$.
It is easy to show that $V(0, a_1, r)$ is a convex, compact subset of $\mathbb{C}$ with a non-empty interior. Consequently,
$\partial V(0, a_1, r)$ is a Jordan curve. The following theorem, which we will need later, was proved in \cite{BonkDiss} and \cite{Terada}. \begin{theorema}
	Let $a_1\in [0,1]$ and $a\in [0,r_1]$ be the unique root of the equation $|a_1|=\phi_1(a).$ Then
	$$	\partial V(0,a_1,r) =(T_af_1)^{\prime}(r\partial \mathbb{D}), \quad 0< r\le g_a(r_1).$$
\end{theorema}

\vspace{2mm}
\section{Coefficients estimates} \label{secCoeff}

This chapter is devoted to the coefficients estimates in the Bloch class. Let us first formulate the following general theorem, which describes the coefficients of the Bloch functions, which was formulated by V.V. Peller in \cite{Pel}.
\begin{theorema} 
	1. If $f(z)=\sum_{n\ge 0}a_nz^n$ is a Bloch function, then 
	$$ 
	\sup_n\sum_{k=2^n}^{2^{n+1}-1}|a_k|^2<\infty; 
	$$ 
	2. If $\{d_n\}$ is a sequence of non-negative real numbers such that 
	$$ 
	\sup_n\sum_{k=2^n}^{2^{n+1}-1}d_k^2<\infty, 
	$$ 
	then there exists a Bloch function $f(z)=\sum_{n\ge 0}a_nz^n$ such that 
	$ 
	| a_n|\ge d_n 
	$ 
	for all $n\ge 0$.
\end{theorema}
The estimates for the sums of squared moduli of coefficients with constants were also studied in the works \cite{AvkhKay}, \cite{trunc}, \cite{trunc2}, \cite{KWOnsum} and \cite{KWCoeffPr}.
In this chapter we will prove the  estimates for the coefficients in the class $\mathcal{B}_c$ in terms of the modulus of the first coefficient.

In the work \cite{Wirths}, using the Cauchy integral formula, it was shown that if $c>0,$ then
$$\sup{\{|b_{n+1}|: f\in \mathcal{B}_c\}}= c_n=\Big(\dfrac{n+2c}{2c}\Big)^c\Big(\dfrac{n+2c}{n}\Big)^{n/2}\dfrac{1}{n+1}, \quad n\ge 1.$$
For another proof of this fact, see (\cite{KWCoeffPr}, Corollary 2).

We now aim to obtain the estimates for the $n$-th coefficient of the functions from the class $\mathcal{B}_c$ that are asymptotically sharp as $c \to 0$, and to extend the following inequality, known as the Wiener inequality:
\begin{equation}\label{Win}
	|a_n|\le 1-|a_0|^2, \quad f(z)=\sum_{n\ge 0}a_nz^n: \: |f(z)|\le 1, \: z\in \mathbb{D}. 
\end{equation}
To do this, we will need the concept of subordinate functions.
\begin{definition}
	Let $f$ and $g$ be the functions analytic in $\mathbb{D}$. We say that $f$ is subordinate to $g$ in $\mathbb{D}$, denoted by $f \prec g$, if there exists an analytic function $\omega$ such that $|\omega(z)| \le 1$ for $z \in \mathbb{D}$, $\omega(0) = 0$, and
	$f(z) = g(\omega(z))$ for $z \in \mathbb{D}$.
\end{definition}

\newtheorem*{26}{Properties}

\begin{26}
	
1. If $g$ is univalent, then the subordination
$f\prec g$ is equivalent to $f(\mathbb{D})\subset g(\mathbb{D}) \hspace{2mm} \text{and} \hspace{2mm} f(0)=g(0).$
	
	2. If $f\prec g$ in $\mathbb{D},$ then $|f^{\prime}(0)|\le |g^{\prime}(0)|.$
\end{26}

We state a well-known theorem that provides an extrapolation of inequality \ref{Win} in the full sense for the second coefficient of the function from the class $\mathcal{B}_c.$
\begin{theorema}[K.-J. Wirths, \cite{Wirths}]
	Let $f\in \mathcal{B}_c,$ $c>0,$ $f(z)=\sum_{n\ge 1}a_nz^n,$ $a\in [0,r_1].$ Then
	\begin{align*}
		\max\Bigl\{|a_2|: \: f\in \mathcal{B}_c, \:f(z)=\sum_{n\ge 1}a_nz^n,\: |a_1|=\phi_1(a)\Bigr\}
		\\ = \big|\widehat{T_af_1}(2)\big|=c_1(1-a^2)^c(1-(1+2c)a^2). 
	\end{align*}
\end{theorema}
Let us introduce the following notation:
$$\phi_2(a):=c_1(1-a^2)^c(1-(1+2c)a^2).$$
\newtheorem{30.00}{Theorem}

\begin{30.00} \label{na_n}
	Let $a\in [0,1]$ and let $c>0$ be chosen such that $a<\frac{1}{\sqrt{1+2c}}.$ Then the following inequalities hold:
	$$2\phi_2(a)\le \sup n|a_n|\le (g_a(r_1))^{2-n} \cdot2\phi_2(a), \quad n\ge 2,$$
	where the supremum is taken over all functions $f\in \mathcal{B}_c$ such that $f(z)=\sum_{n\ge 1}a_nz^n$ and $|a_1|=\phi_1(a).$
\end{30.00}
\begin{proof}[Proof]Let us first prove the upper bound. Since the function $(T_af_1)^{\prime}$ is univalent in the hyperbolic disk $|g_a(z)|\le r_1$, and this disk contains the Euclidean disk $|z|\le g_a(r_1)$, it follows that $V(0,a_1,r)=(T_af_1)^{\prime}(r\overline{\mathbb{D}})$ for $r\le g_a(r_1)$. This implies that if $f\in \mathcal{B}_c$, then $f^{\prime}(r\overline{\mathbb{D}})\subset (T_af_1)^{\prime}(r\overline{\mathbb{D}})$ for $r\le g_a(r_1)$. Consequently, given the univalence of $(T_af_1)^{\prime}$, we have
	$$f^{\prime}(rz)\prec (T_af_1)^{\prime}(rz), \quad r\le g_a(r_1).$$
	Let
	$$f^{\prime}(rz)=\sum_{n\ge 0}(n+1)r^{n}a_{n+1}z^{n} \hspace{2mm}\text{and} \hspace{3mm} (T_af_1)^{\prime}(rz)=\sum_{n\ge 0}(n+1)r^{n}b_{n+1}z^{n}.$$
	By Property 2 of subordinate functions,
	$|a_2|\le \phi_2(a).$
	Consider the symmetrization of the function $f^{\prime}(rz):$
	\begin{multline*}
		F_n(z):=\sum_{k=0}^{n-1}\dfrac{f^{\prime}(re^{i\frac{2\pi k}{n}}z)}{n}
		\\ =a_1+(n+1)r^na_{n+1}z^n+(2n+1)r^{2n}a_{2n+1}z^{2n}+...\in (T_af_1)^{\prime}(r\overline{\mathbb{D}}). 
	\end{multline*}
	The latter inclusion follows from the convexity of the set $(T_af_1)^{\prime}(r\overline{\mathbb{D}})$ (it is convex because the set $V(0,a_1,r)$ is convex). This holds for all $z\in \mathbb{D},$ therefore
	
	$$\tilde{F_n}(z):=a_1+(n+1)r^na_{n+1}z+(2n+1)r^{2n}a_{2n+1}z^{2}+... \in (T_af_1)^{\prime}(r\overline{\mathbb{D}}).$$
	Consequently, 	$$\tilde{F_n}(z)\prec (T_af_1)^{\prime}(rz), \quad r\le g_a(r_1).$$
	By applying Property 2 of subordinate functions once again, we obtain
	\begin{align*}
		(n+1)r^n|a_{n+1}|\le 2r\phi_2(a), \quad 0\le r\le g_a(r_1)
		\\  \implies n|a_{n}|\le 2g_a^{2-n}(r_1)\phi_2(a), \quad n\ge 2.
	\end{align*}
	Now, let us prove the lower bound. To this end, let us consider the function
	$$g_n(z)=\int_{0}^{z}(T_af_1)^{\prime}(\zeta^{n-1})d\zeta=\sum_{k\ge 1}b_kz^k.$$
	It is straightforward to calculate the $n$-th coefficient of the function $g_n$:
	$$n|b_n|=|\widehat{T_af_1}(2)|=\phi_2(a).$$
\end{proof}
\textbf{Remark 1} Since $g_a(r_1)=\dfrac{\frac{1}{\sqrt{1+2c}}-a}{1-a\frac{1}{\sqrt{1+2c}}}\rightarrow 1$ as $c\rightarrow 0,$ the upper and lower bounds in Theorem \ref{na_n} are asymptotically sharp and tend to $1-a^2.$

\vspace{2mm}
\textbf{Remark 2} It follows from the proof of Theorem \ref{na_n} that one can first fix a function $f\in \mathcal{B}_c,$ $f(z)=\sum_{n\ge 1}a_nz^n,$ and then choose $a\in [0,r_1]$ such that $|a_1|=\phi_1(a).$ In this case, we also have
$$n|a_n|\le (g_a(r_1))^{2-n}2\phi_2(a), \quad n\ge 2,$$
but now, as $c$ tends to zero, $a$ tends to $|a_1|.$ By taking the limit, we obtain the inequality \ref{Win}.

\vspace{5mm}
\section{Schwarz--Pick inequalities in the class $\mathcal{B}_c$}\label{sectionSP}

In \cite{Wirths}, K.-J. Wirths proved an analogue of the Schwarz--Pick inequality for the Bloch classes, which provides a solution to Problem \ref{Problem} for $n=2$.
\begin{theorema}\label{Wirth}
	Let $z\in \mathbb{D}$, $a\in [0,1)$, and let $c>0$ be chosen such that $a<\frac{1}{\sqrt{1+2c}}$. Then
	\begin{align*}
		\sup\bigg\{\bigg|\dfrac{f^{\prime \prime}(z)}{2}\bigg|\dfrac{(1-|z|^2)^{2+c}}{1-a^2}: \:\: f\in \mathcal{B}_c,\:
		|f^{\prime}(z)|{(1-|z|^2)^c}=\phi_1(a)\bigg\} \\
		=2c_1(1-a^2)^c\Big(1+\frac{2ac(|z|-a)}{1-a^2}\Big). 
	\end{align*}
\end{theorema}

In this chapter, we derive the estimates for the $(n+1)$-th derivative in the class $\mathcal{B}_c$ in terms of $|f^{\prime}(z)|$ and $|z|$. While these estimates are not sharp, they converge to the Ruscheweyh inequality (Theorem \ref{Ruscheweyh}) as $c\to 0$.

\begin{30.00}\label{main} 
	Let $z\in \mathbb{D},$ $n\ge 1,$ $a\in [0,1)$ and $c>0$ be chosen so that $a<\frac{1}{\sqrt{1+2c}}.$ 
	Then 
	\begin{align*} 
		\\
		2c_1(1-a^2)^{c-1} 
		\left| 
		\left. 
		\frac{1}{n!}\frac{d^n}{dx^n} 
		\left( 
		\frac{(x-a)(1-|z|x)^{2c}(1+|z|x)^{n-1}} 
		{(1-ax)^{2c+1}} 
		\right) 
		\right|_{x=0} 
		\right| \\ \\ 
		\le \sup\bigg\{\bigg|\dfrac{f^{(n+1)}(z)}{n!}\bigg|\dfrac{(1-|z|^2)^{n+c}}{1-a^2}: \:\: f\in \mathcal{B}_c,\: 
		|f^{\prime}(z)|{(1-|z|^2)^c}=\phi_1(a)\bigg\} \\ \\ 
		\le C_{n+2c-1}^n|z|^n\frac{\phi_1(a)}{1-a^2} 
		+\frac{2\phi_2(a)}{1-a^2} \sum_{k=0}^{n-1}C_{n+2c-1}^{k}(g_a(r_1))^{1+k-n}{|z|}^{k}. 
	\end{align*}
\end{30.00}

\textbf{Remark 1} Let us define
$$A(n,z,a):=	\lim_{c\rightarrow 0}\sup\bigg\{\bigg|\dfrac{f^{(n+1)}(z)}{n!}\bigg|\dfrac{(1-|z|^2)^{n+c}}{1-a^2}: \:\: f\in \mathcal{B}_c,\:
|f^{\prime}(z)|{(1-|z|^2)^c}=\phi_1(a)\bigg\}$$
Then, from Theorem \ref{main}, the following inequalities follow:
$$(a+|z|)^{n-1}
\le A(n,z,a)
\le (1+|z|)^{n-1}.
$$
Moreover,
$$\lim_{a\rightarrow1}A(n,z,a)=(1+|z|)^{n-1}.$$

\vspace{4mm}
\textbf{Remark 2} If one first fixes a function $f\in \mathcal{B}_c$ and a number $c>0$ in Theorem \ref{Wirth}, then the resulting inequality implies the Ruscheweyh inequality \ref{Rusch}. That is, if
$c>0,$ $n\ge 1,$ $z\in \mathbb{D},$
$f\in \mathcal{B}_c,$ and $a\in [0,r_1]$ is chosen such that
$|f^{\prime}(z)|(1-|z|^2)^c=\phi_1(a),$ then
\begin{multline}\label{AsymRusch}
	\bigg|\dfrac{f^{(n+1)}(z)}{n!}\bigg|(1-|z|^2)^{n+c}
	\le C_{n+2c-1}^n|z|^n\phi_1(a)
	+2\phi_2(a) \sum_{k=0}^{n-1}C_{n+2c-1}^{k}(g_a(r_1))^{1+k-n}{|z|}^{k}. 
\end{multline}
In this case, $a$ depends on $c,$
$\lim_{c\rightarrow 0} a(c)=|f^{\prime}(z)|,$ and
$$	\lim_{c\rightarrow 0}2\phi_2(a)=\lim_{c\rightarrow 0}\frac{(1+2c)^{c+1/2}}{(2c)^c}(1-a^2)^c(1-(1+2c)a^2)= 1-|f^{\prime}(z)|^2.$$
Therefore, the right-hand side of inequality \eqref{AsymRusch} tends to $(1+|z|)^{n-1}(1-|f^{\prime}(z)|^2).$

The following fact follows from the proven theorem. 
Let $c>0$ and $n\ge 1.$
If $f\in \mathcal{B}_c,$ then
$$
\sup_{z\in \mathbb{D}}	\bigg|\dfrac{f^{(n+1)}(z)}{n!}\bigg|(1-|z|^2)^{n+c}<\infty. 
$$

In fact, this result can be proved using elementary methods. Specifically, we can consider the circle $\left\{|\zeta-z|=R\right\},$ where
$$R=r(1-|z|^2), \quad r\in (0,1),$$
and, by applying the triangle inequality, show that
$1-|\zeta|^2\ge (1-r)(1-|z|).$ Consequently,
$$|f^{\prime}(\zeta)|\le \dfrac{1}{(1-r^2)^c(1-|z|)^c}.$$ Furthermore, using Cauchy's integral formula and the elementary estimate $1+|z|<2,$ one can demonstrate that
$$
|f^{(n+1)}(z)|(1 - |z|^2)^{c+n} \leq \frac{2^{c+n} \cdot n!}{r^{n}(1-r)^c}.$$
Optimizing with respect to $r$ yields the following estimate:
\begin{equation} \label{easy}
	|f^{(n+1)}(z)|(1 - |z|^2)^{n+c} \leq \frac{2^{n+c} \cdot n! \cdot (n+c)^{n+c}}{n^{n} \cdot c^c}.
	\end{equation} 
	Using the upper bound in Theorem \ref{main}, one can improve the previous estimate for $n=2$:
	
	\begin{30.00}\label{third} If $f\in
\mathcal{B}_c,$ $c>0,$ then
$$|f^{(3)}(z)|(1 - |z|^2)^{2+c} \le \frac{(1 + 2c)^{c + 1/2}}{(2c)^c} \cdot \left( c\sqrt{1 + 2c} + 3 + 2c - \frac{1}{1 + 2c} \right).$$
\end{30.00}
\vspace{3mm}

It is easy to show that for all $c>0,$ this new bound for the modulus of the third derivative is better than the estimate \ref{easy} obtained via elementary methods.

\vspace{7mm}

\section{Proofs of the Theorems in Chapter \ref{sectionSP}}\label{secProof}

\begin{proof}[Proof of Theorem \ref{main}]
	We first prove the upper bound. Let 
$$h(\zeta):=T_{-z}f_1(\zeta)=\int_{0}^{\zeta}f_1^{\prime}(g_{-z}(t))(g_{-z}^{\prime}(t))^cdt=\sum_{k\ge1}b_k\zeta^k.$$ 
Then $$f^{\prime}(g_{-z}(\zeta))=\dfrac{h^{\prime}(\zeta)}{(g_{-z}(\zeta))^c}.$$ 
According to the Cauchy integral formula, 
$$\dfrac{f^{(n+1)}(z)}{n!}=\dfrac{1}{2\pi i}\int_{\xi(\Gamma)}\dfrac{f^{\prime}(\xi)}{(\xi-z)^{n+1}}d\xi,$$ 
where $\Gamma$ is a  a positively oriented circle with center at zero and $\xi(\zeta)=g_{-z}(\zeta)=\dfrac{\zeta+z}{1+\bar{z}\zeta}.$

Thus, $$\dfrac{1}{2\pi i}\int_{\xi(\Gamma)}\dfrac{f^{\prime}(\xi)}{(\xi-z)^{n+1}}d\xi=\dfrac{1}{2\pi i(1-|z|^2)^{n+c}}\int_{\Gamma}\dfrac{h^{\prime}(\zeta)(1+\bar{z}\zeta)^{n+2c-1}}{\zeta^{n+1}}d\zeta.$$ 
Let us denote $H(\zeta):=h^{\prime}(\zeta)(1+\bar{z}\zeta)^{n+2c-1}.$ Then 
\begin{align}\label{summ} 
	\dfrac{f^{(n+1)}(z)}{n!}=\dfrac{1}{(1-|z|^2)^{n+c}}\frac{H^{(n)}(0)}{n!} \nonumber 
	\\ 
	=\dfrac{1}{(1-|z|^2)^{n+c}}\sum_{k=0}^{n}C_{n+2c-1}^{n-k}(k+1)b_{k+1}\bar{z}^{n-k}. 
\end{align}
Note that
$$|b_1|=|f^{\prime}(z)|(1-|z|^2)^c=\phi_1(a).$$
Since $h\in \mathcal{B}_c,$ it follows from Theorem \ref{na_n} that

\begin{equation}\label{qwe}
	k|b_k|\le 2(g_a(r_1))^{2-k}\phi_2(a), \quad k\ge 2.
\end{equation}
The upper bound in the statement of the theorem follows from the triangle inequality applied to \eqref{summ} and the inequality \eqref{qwe}.
	\vspace{2mm}
	
Now let us prove the lower bound. Consider the function
\begin{equation}\label{l(zeta)}
	l(\zeta):=\int_0^{\zeta}\dfrac{(T_af_1)^{\prime}\big(\frac{\bar{z}}{|z|}g_z(t)\big)}{\big(g_{-z}^{\prime}(g_z(t))\big)^c}dt, \quad z\in \mathbb{D}, \:c>0.
\end{equation}
Let $F(t)$ be the integral function in the definition of $l.$ Then
$$
\frac{\ell^{(n+1)}(z)}{n!}
=
\frac{1}{2\pi i}
\int_{\gamma}
\frac{F(t)}{(t-z)^{n+1}}\,dt,
$$
where $\gamma$ is a positively oriented circle
centered at $z$.

Let us replace the variable
$$
u=g_z(t)=\frac{t-z}{1-\overline z\,t}.
$$
Then
$$
\frac{\ell^{(n+1)}(z)}{n!}
\frac{(1-|z|^2)^{n+c}}{1-a^2}
=
\frac{1}{1-a^2}\frac{1}{2\pi i}
\int_{\gamma}
\frac{(T_af_1)'\big(\frac{\bar{z}}{|z|}u\big)
	(1-\overline z\,u)^{2c}
	(1+\overline z\,u)^{n-1}}
{u^{n+1}}\,du.
$$
Let $x=\frac{\bar{z}}{|z|}u.$ Then
$$
\frac{\ell^{(n+1)}(z)}{n!}
\frac{(1-|z|^2)^{n+c}}{1-a^2}
=
2c_1(1-a^2)^{c-1}\Big(\frac{\bar{z}}{|z|}\Big)^n
\frac{1}{2\pi i}
\int_{\gamma}
\frac{(x-a)(1-|z|x)^{2c}(1+|z|x)^{n-1}}
{(1-ax)^{2c+1}x^{n+1}}\,dx.$$
The desired
lower bound now follows from the Cauchy integral formula applied to the last integral.
\end{proof}

\vspace{2mm}
\textbf{Remark} Note that in  Theorem \ref{Wirth}, the extremal function is given by
$$r(\zeta):=\int_0^{\zeta}\dfrac{(T_{-a}f_1)^{\prime}\big(\frac{\bar{z}}{|z|}g_z(t)\big)}{\big(g_{-z}^{\prime}(g_z(t))\big)^c}dt, \quad z\in \mathbb{D}, \:c>0.$$
The function $l$ (see formula \ref{l(zeta)}) is obtained from the function $r$  by replacing $-a$ with $a.$

\vspace{3mm}
\begin{proof}[Proof of the Theorem \ref{third}]
	Let $E$ be the right-hand side of the inequality in Theorem   \ref{main} for $n=2,$ that is
	$$	E=2c_1(1-a^2)^c
	\left[
	c(1+2c)a|z|^2+
	\bigl(1-(1+2c)a^2\bigr)
	\left(\frac{1}{g_a(r_1)}+(1+2c)|z|\right)
	\right].
	$$
	Considering that $|z|<1$, we get
	\begin{align*}
		\frac{E}{2c_1}
		<
		(1-a^2)^c
		\left[
		c(1+2c)a+
		\bigl(1-(1+2c)a^2\bigr)
		\left(
		\frac{\sqrt{1+2c}-a}{1-a\sqrt{1+2c}}+1+2c
		\right)
		\right]
		\\ \\ = (1-a^2)^c(1+2c+\sqrt{1+2c}
		+c(3+2c)a
		-\bigl((1+2c)^2+\sqrt{1+2c}\bigr)a^2).
	\end{align*}
	Further, the analysis of the quadratic polynomial in parentheses gives the statement of the theorem.
\end{proof}

\vspace{7mm}
\section{Bohr-type inequalities in the Bloch classes}
In \cite{Bohr}, H. Bohr proved the following inequality, which is now known as the Bohr inequality.
\begin{theorema}
	Let $f$ be an analytic function in $\mathbb{D}$ with $f(z)=\sum_{n\ge 0}a_nz^n$ for $z\in \mathbb{D}$. Then
	$$\sum_{n\ge 0}|a_n|r^n\le \|f\|_{\infty}, \quad 0\le r\le 1/3.$$
	Moreover, the constant $1/3$ is sharp.
\end{theorema}
Since the mid-1990s, when P. Dixon applied the Bohr inequality to solve a long-standing problem concerning the characterization of Banach algebras \cite{Dixon05}, a large number of generalizations, modifications, and applications of this theorem have appeared  (see, for example, \cite{BPS}, \cite{BCG}, \cite{BhowDas}, \cite{Bombb}, \cite{Ann.Math.}, \cite{Khas}--\cite{KPS}). In \cite{KhasBohrBloch} and \cite{KPS}, the problem of estimating the majorant series in terms of the Bloch norm was considered:
\begin{theorema}[I. Kayumov, S. Ponnusamy, N. Shakirov, R. Khasianov]
	If $f\in \mathcal{B}$ and $f(z)=\sum_{n\ge 1}a_nz^n,\: z\in \mathbb{D},$ then
	\begin{equation*}\label{BohrBloch}
		\sum_{n\ge1}|a_n|r^n\le 1, \quad 0\le r\le 0.563777...
	\end{equation*}
\end{theorema}
A general problem concerning the invariance of properties of analytic functions under rotations of their Taylor coefficients (or replacing them with their moduli) was considered by H. Boas in \cite{Boas}. In 2023, the author investigated this problem in the context of weighted Bloch classes. To state the corresponding theorem, we recall the definition of the weighted Bloch class. A function $f$, analytic in $\mathbb{D}$, is said to belong to the weighted Bloch class with weight $\omega(r)>0,$ $\:r\in [0,1),$ if
$$\|f\|_{\mathcal{B}(\omega)}:=\sup_{z\in \mathbb{D}}\omega(|z|)|f^{\prime}(z)|<\infty.$$
\begin{theorema}[R. Khasianov, \cite{KhasBohrBloch}]
	Let $f\in \mathcal{B}_{\omega}$. Then
	$$\Big|\Big|\sum_{n\ge 0} |a_n|\Big(\dfrac{z}{\sqrt{2}}\Big)^n\Big|\Big|_{\mathcal{B}(\omega)} \le ||f||_{\mathcal{B}(\omega)}.$$
	This inequality is sharp, i.e. turns to equality for some nonzero $f\in \mathcal{B}(\omega)$, if and only if there exists $r_0\in\Big[\dfrac{1}{\sqrt{2}}, 1\Big]$, such that for all $r\in[0,1)$ the inequality $$\dfrac{\omega(r)}{\omega(r_0)}\le \min{\Big(2-\dfrac{r}{r_0}; \dfrac{\sqrt{2}r_0+r}{\sqrt{2}r+r_0}\Big)}.  \\$$ 
	holds. Extremal functions up to multiplication by a constant have the following form: 
	$$\int_{z_0}^{z}\dfrac{z/r_0-e^{i\phi}/\sqrt{2}}{1-e^{-i\phi}z/(\sqrt{2}r_0)}dz+C, \quad \phi \in [0,2\pi], \: z_0\in \mathbb{D}, \: C\in \mathbb{C}.$$
\end{theorema}
In \cite{PRW}, the problem of estimating of the functional $(1-r^2)^{c}\sum_{n\ge 1}n|a_n|r^{n-1}$ was considered. It was showed that if $c\in\mathbb{N},$ then this inequality is true only for $r=0,$ however, if we consider it for functions with  a fixed modulus of the initial coefficient $a\in[0,1)$, then there exist $r>0,$ for which such an inequality holds. Namely, they proved the following theorem.
\begin{theorema}\label{PWR}
	Let $f \in \mathcal{B}_c$, $c > 0$,  $|f'(0)| = a \in [0, 1)$ and $f(z) = \sum_{n\ge 1} a_n z^n, \: z\in \mathbb{D}$. Then we have
	
	\begin{equation*}
		(1 - r^2)^c \sum_{n\ge 1} n|a_n| r^{n-1} \leq 1, \quad  r \leq r_0(a, c),
	\end{equation*}
	where $r_0(a, c)$ is the smallest positive root of the equation
	\begin{equation*}
		\left(\frac{e}{2c}\right)^c  \sum_{n\ge 1} (n + 2c)^c r^n  = 1 - a.
	\end{equation*}
\end{theorema}
For $c=1,2,3$, sharper estimates were also found for the best $r$ in this problem. They will be given in the Chapter \ref{seccompute}.

\vspace{4mm}
\section{Majorant Series of the derivatives estimates}\label{secEstim}
In this paper, we consider the problem of  estimating the majorant series of the derivative (first without the weight $(1-r^2)^c$) in the Bloch classes. We first consider this for all functions in the class $\mathcal{B}_c$ and prove that for all $c>0,$ the corresponding inequality holds  only when $r = 0$. Then we demonstrate that for a fixed modulus of the initial coefficient $a \in [0, 1)$, there exists an $r > 0$ for which the required inequality holds. \newtheorem{320}{Proposition}
\begin{320}
	Let $c>0.$ Then, for any $r>0,$ there exists a function $f\in \mathcal{B}_c,$ $f(z)=\sum_{n\ge 1}a_nz^n,$ such that
	$$\sum_{n\ge 1}n|a_n|r^{n-1}>\|f\|_{\mathcal{B}_c}.$$
\end{320}
\begin{proof}[Proof]
	Let $$f_a(z):=\int_{0}^{z}(g_a^{\prime}(\zeta))^cd\zeta, \quad a\in \mathbb{D}.$$
	Note that $f_a\in \mathcal{B}_c.$ If $f_a(z)=\sum_{n\ge 1}a_nz^n,$ then
	$$\sum_{n\ge 1}n|a_n|r^{n-1}=\bigg(\dfrac{1-a^2}{(1-ar)^2}\bigg)^c.$$
	The latter expression is greater than one if $r>\dfrac{1-\sqrt{1-a^2}}{a}.$ However, $\dfrac{1-\sqrt{1-a^2}}{a}\rightarrow 0$ as $a\rightarrow 0.$ This implies the required proposition.
\end{proof}
\begin{30.00}
	\label{R_B(a,c)}
	Let $c>0,$ $b\in[0,1),$ and let $R_B(b,c)$ be the supremum of the set of numbers $R>0$ such that for all functions $f\in \mathcal{B}_c$ with the expansion $f(z)=\sum_{n\ge 1}a_nz^n,$ $|a_1|=b,$ the following inequality holds:
	$$\sum_{n\ge 1}n|a_n|r^{n-1}\le \|f\|_{\mathcal{B}_c}, \quad 0\le r\le R.$$
	If $a\in[0,r_1),$ then we have
	$$  \dfrac{g_{a}(r_1)}{1+2g_{a}(r_1)\frac{\phi_2(a)}{1-\phi_1(a)}}\le R_B(\phi_1(a), c)\le R_u(\phi_1(a),c) ,$$
	where $R_u(\phi_1(a),c)$ is the root of the equation
	$$\frac{r - a}{(1 - ar)^{2c+1}} = \frac{(2c)^c}{(1 + 2c)^{c+1/2}(1 - a^2)^c} - 2a.$$
\end{30.00}

\begin{proof}[Proof]
	Let $a\in [0,r_1)$ be chosen such that $|b_1|=\phi_1(a).$ Using Theorem \ref{na_n}, we obtain the following estimate:
	$$\sum_{n\ge 1}n|a_n|r^{n-1}\le \phi_1(a)+\sum_{n\ge 2}g_a^{2-n}(r_1)\cdot 2\phi_2(a)r^{n-1}.$$ The last expression is at most one if $$r\le\dfrac{g_{a}(r_1)}{1+2g_{a}(r_1)\frac{\phi_2(a)}{1-\phi_1(a)}}.$$
	This implies that $$R(\phi_1(a),c)\ge \dfrac{g_{a}(r_1)}{1+2g_{a}(r_1)\frac{\phi_2(a)}{1-\phi_1(a)}}, \quad 0\le a< r_1.$$
	Using the function $T_af_1,$ we obtain an upper bound for $R_B(\phi_1(a),c).$ Let $T_af_1(z)=\sum_{n\ge 1}b_nz^n,$ then
	$$b_n=2c_1(1 - a^2)^c \cdot \frac{a^{n-2}}{n!} \cdot \frac{\Gamma(2c + n - 1)}{\Gamma(2c + 1)} \left[ (n - 1) - a^2(2c + n - 1) \right], \quad n\ge 2.$$
	Note that $b_1=-\phi_1(a)<0$ and $b_n>0$ for $n\ge 2.$ Therefore,
	\begin{align*}\sum_{n\ge 1}n|b_n|r^{n-1}=\phi_1(a)+\sum_{n\ge 2}nb_nr^{n-1} \\=2\phi_1(a)+\sum_{n\ge 1}nb_nr^{n-1}=2\phi_1(a)+(T_af_1)^{\prime}(r)
		\\ = 4 a c_1 (1 - a^2)^c + 2 c_1 (1 - a^2)^c \frac{r - a}{(1 - ar)^{2c+1}}
	 \\ =2c_1(1 - a^2)^c \left[ 2a + \frac{r - a}{(1 - ar)^{2c+1}} \right]. 
\end{align*}
The last expression is greater than one if $r>R_u(\phi_1(a),c),$ which proves the upper bound for $R_B(\phi_1(a),c).$
\end{proof}

\vspace{5mm}

\section{Alternative estimates for $R_B(b,c)$}\label{secAlt}

\begin{30.00}\label{alter}
	Let $R_B(b,c)$ be the function defined in Theorem \ref{R_B(a,c)}. Let
	$$R^*_l(b,c,\rho)=\frac{-b(1 - \rho^{2c})^{2c}(\rho^{2c} + 1) + \sqrt{b^2(1 - \rho^{2c})^{4c}(\rho^{2c} - 1)^2 + \frac{4\rho^{2c}\left(1 - b^2(1 - \rho^{2c})^{2c}\right)^2}{(1 - b)^2}}}{2 \left( \frac{\left(1 - b^2(1 - \rho^{2c})^{2c}\right)^2 - b^2(1 - \rho^{2c})^{4c}(1 - b)^2}{(1 - b)^2(1 - \rho^{2c})^c} \right)}.$$ Then, for all $\rho\in [0,1)$ and $b\in[0,1)$ satisfying the condition $\dfrac{R^*_l(b,c,\rho)}{(1-\rho^{2c})^{c/2}\rho^{2c}}<b<1$, the following inequality holds:
	\begin{align*}
		R_B(b,c)\ge R^*_l(b,c,\rho).
	\end{align*}
\end{30.00}

\newtheorem{33}{Lemma}
\begin{33}\label{LemmaBohr}	Let $f\in \mathcal{B}_c$ and $f(z)=\sum_{n\ge 1}a_nz^n, \: z\in \mathbb{D}.$ Let $|a_1|=b.$ If $\rho \in (0,1)$ and $y\in (0,\rho^c),$ then
$$\sum_{n\ge 2}n^2|a_n|^2y^{2n}\le \bigg(\dfrac{1}{(1-\rho^{2c})^{2c}b} - b\bigg)^2 \dfrac{(1-\rho^{2c})^{2c}b^2\frac{y^4}{\rho^{2c}}}{1-(1-\rho^{2c})^{2c}b^2\frac{y^2}{\rho^{2c}}}.$$
\end{33}

\begin{proof}[Proof]

Since $|f^{\prime}(z)|(1-|z|^2)^c\le 1$ for $z\in \mathbb{D},$ we have
$$|f^{\prime}(\rho^c z)|\le \dfrac{1}{(1-\rho^{2c}|z|^2)^c}\le \dfrac{1}{1-\rho^{2c}}\quad \text{for } z\in \mathbb{D}.$$
Let $g(z):=(1-\rho^{2c})e^{-i\arg{a_1}}f^{\prime}(\rho^cz)$ for $z\in \mathbb{D}.$ Then $|g(z)|\le 1$ for $z\in \mathbb{D}.$ Since $g(0)=(1-\rho^{2c})b,$ it follows from the properties  of subordinate functions that
$$g(z)\prec\dfrac{z+(1-\rho^{2c})^cb}{1+(1-\rho^{2c})^cbz}.$$
Consequently,
$$f^{\prime}(\rho^cz)\prec \dfrac{e^{i\arg{a_1}}}{(1-\rho^{2c})^c}\dfrac{z+(1-\rho^{2c})^cb}{1+(1-\rho^{2c})^cbz}.$$
By Littlewood's theorem, for $x\in [0,1)$, we have
\begin{multline*}
\sum_{n\ge 2}n^2|a_n|^2(\rho^cx)^{2n-2}\le\sum_{n\ge 2}\bigg(\dfrac{1}{(1-\rho^{2c})^{2c}b}-b\bigg)^2(1-\rho^{2c})^{2c(n-1)}(bx)^{2(n-1)} \\
=\bigg(\dfrac{1}{(1-\rho^{2c})^{2c}b}-b\bigg)^2\dfrac{(1-\rho^{2c})^{2c}\phi_1^2(a)x^4\rho^{2c}}{1-(1-\rho^{2c})^{2c}b^2x^2}. 
\end{multline*}
By making the substitution $y=\rho^cx,$ we obtain the statement of the lemma.
\end{proof}

\begin{proof}[Proof of Theorem \ref{alter}]
Let $\mu<1$ be chosen such that $\frac{r}{\mu}\le \rho^{2c}.$ Let us use the Cauchy-Bunyakovsky inequality, as well as Lemma \ref{LemmaBohr}:
\begin{align*} 
	\sum_{n\ge 1}n|a_n|r^{n-1}=b+r^{-1}\sum_{n\ge 2}n|a_n|\Big(\frac{r}{\mu}\Big)^n\mu^n 
	\\ \le b+r^{-1}\sqrt{\sum_{n\ge 2}n^2|a_n|^2\Big(\frac{r}{\mu}\Big)^{2n}}\dfrac{\mu}{\sqrt{1-\mu^2}} 
	\\ \le b+\Big(\dfrac{1}{(1-\rho^{2c})^{2c}b}-b\Big) \dfrac{(1-\rho^{2c})^cb\frac{r}{\rho^c}}{\sqrt{1-(1-\rho^{2c})^{2c}b^2\big(\frac{r}{\mu}\big)^2\frac{1}{\rho^{2c}}}}\dfrac{1}{\sqrt{1-\mu^2}}.
\end{align*}
We choose $\mu=\sqrt{br}(1-\rho^{2c})^{c/2}.$ Substituting this into the last inequality, we obtain
\begin{align*}
	\sum_{n\ge 1}n|a_n|r^{n-1}\le
	b+\Big(\dfrac{1}{(1-\rho^{2c})^{2c}b}-b\Big)
	\\ \cdot \dfrac{(1-\rho^{2c})^cb\frac{r}{\rho^c}}{\sqrt{1-(1-\rho^{2c})^{2c}\frac{rb}{(1-\rho^{2c})^{c}}\frac{1}{\rho^{2c}}}}\dfrac{1}{\sqrt{1-{br}(1-\rho^{2c})^{c}}}:=J(b,c).
\end{align*}

Thus,
$R_B(b,c)$ is greater than or equal to $R_l^*(b,c,\rho),$ which is the positive root of the equation $J(b,c)=1,$ provided that $\frac{R_l^*(b,c,\rho)}{\mu}<\rho^{2c},$ that is, under the condition $$\frac{R_l^*(b,c,\rho)}{(1-\rho^{2c})^{c/2}\rho^{2c}}<b<1,$$
which completes the proof.
\end{proof}

\vspace{4mm}
\section{Calculations} \label{seccompute}
Recall that by $R_B(b,c)$ we denote the supremum of the set of numbers $R>0,$ such that for all functions $f\in\mathcal{B}_c$ with $f(z)=\sum_{n\ge 1}a_nz^n$ and $|a_1|=b$, 
$$\sum_{n\ge 1}n|a_n|r^{n-1}\le \|f\|_{\mathcal{B}_c}, \quad 0\le r\le R$$
holds.
In Theorem \ref{R_B(a,c)} it was shown that if $b=\phi_1(a)\in[0,1)$, then
$$\dfrac{g_{a}(r_1)}{1+2g_{a}(r_1)\frac{\phi_2(a)}{1-\phi_1(a)}}\le R_B(b, c)\le R_u(b,c) ,$$
where $R_u(b,c)$ is the root of the equation
$$\frac{r - a}{(1 - ar)^{2c+1}} = \frac{(2c)^c}{(1 + 2c)^{c+1/2}(1 - a^2)^c} - 2a.$$
Let us introduce the following notation:
$$R_l(b,c):=\dfrac{g_{a}(r_1)}{1+2g_{a}(r_1)\frac{\phi_2(a)}{1-\phi_1(a)}}.$$
In Theorem \ref{alter} the following estimates were proved:
for all $\rho\in [0,1)$ and for $b$ satisfying the condition $\dfrac{R^*_l(b,c,\rho)}{(1-\rho^{2c})^{c/2}\rho^{2c}}<b<1$ we have 
\begin{multline*}
	R_B(b,c)\ge R_l^*(b,c,\rho)
	\\	=	\frac{-b(1 - \rho^{2c})^{2c}(\rho^{2c} + 1) + \sqrt{b^2(1 - \rho^{2c})^{4c}(\rho^{2c} - 1)^2 + \frac{4\rho^{2c}\left(1 - b^2(1 - \rho^{2c})^{2c}\right)^2}{(1 - b)^2}}}{2 \left( \frac{\left(1 - b^2(1 - \rho^{2c})^{2c}\right)^2 - b^2(1 - \rho^{2c})^{4c}(1 - b)^2}{(1 - b)^2(1 - \rho^{2c})^c} \right)}.
\end{multline*}
 Using Wolfram Mathematica we construct tables for these values:
\begin{table}[!ht]
	\centering
	\caption{Calculation results for $c = 3$}
	\begin{tabular}{|c|c|c|c|c|}
		\hline
		\textbf{$b$} & \textbf{$a$} & \textbf{$R_l(b,c)$} & \textbf{$R_u(b,c)$} & \textbf{$R_l^*(b,c,0.9)$} \\ \hline
		0 & 0 & 0.1460... &0.2380...& -   \\ \hline
		0.3 & 0.0725... & 0.1126... & 0.1616...& - \\ \hline
		0.5 & 0.1247... & 0.0916... & 0.1247...& 0.0374... \\ \hline
		0.7 & 0.1849... & 0.0693... & 0.0911...& 0.0225... \\ \hline
		0.9 & 0.2678... & 0.0401... & 0.0520...& 0.0075... \\ \hline
	\end{tabular}
\end{table}

\begin{table}[!ht]
	\centering
	\caption{Calculation results for $c = 2$ }
	\begin{tabular}{|c|c|c|c|c|}
		\hline
		\textbf{$b$} & \textbf{$a$} & \textbf{$R_l(b,c)$}&\textbf{$R_u(b,c)$}&\textbf{$R_l^*(b,c,0.9)$} \\ \hline
		0.0 & 0 & 0.1745...&0.2862... & - \\ \hline
		0.3 & 0.0871... & 0.1351... &0.1939...& -  \\ \hline
		0.5 & 0.1497... & 0.1103... &0.1497...& 0.0454... \\ \hline
		0.7 & 0.2215... & 0.0837... &0.1096...& 0.0269... \\ \hline
		0.9 & 0.3194... & 0.0487... &0.0629... & 0.0089...  \\ \hline
	\end{tabular}
\end{table}

\begin{table}[!ht]
	\centering
	\caption{Calculation results for $c = 1$ }
	\begin{tabular}{|c|c|c|c|c|}
		\hline
		\textbf{$b$} & \textbf{$a$} & \textbf{$R_l(b,c)$}&\textbf{$R_u(b,c)$}&\textbf{$R_l^*(b,c,0.9)$}\\ \hline
		0.0 & 0 & 0.2309...& 0.3849...& - \\ \hline
		0.3 & 0.1170... & 0.1806... &0.2520...& - \\ \hline
		0.5 & 0.2005... & 0.1485... &0.2063...& 0.0854... \\ \hline
		0.7 & 0.2951... & 0.1139... &0.1504...& 0.0416... \\ \hline
		0.9 & 0.4210... & 0.0673... &0.0847...& 0.0131... \\ \hline
	\end{tabular}
\end{table}

\newpage

\begin{table}[!ht]
	\centering
	\caption{Calculation results for $c = 0.5$  }
	\begin{tabular}{|c|c|c|c|c|}
		\hline
		\textbf{$b$} & \textbf{$a$} & \textbf{$R_l(b,c)$}&\textbf{$R_u(b,c)$}&\textbf{$R_l^*(b,c,0.9)$}\\ \hline
		0.0 & 0 & 0.2928... &0.5000...& - \\ \hline
		0.3 & 0.1517... & 0.2324... &0.3168...& - \\ \hline
		0.5 & 0.2588... & 0.1934... &0.2588...& 0.1039... \\ \hline
		0.7 & 0.3780... & 0.1507... &0.1884...& 0.0584... \\ \hline
		0.9 & 0.5310... & 0.0914... &0.1032...& 0.0181... \\ \hline
	\end{tabular}
\end{table}

\newpage

\begin{table}[!ht]
	\centering
	\caption{Calculation results for $c = 0.1$ }
	\begin{tabular}{|c|c|c|c|c|}
		\hline
		\textbf{$b$} & \textbf{$a$} & \textbf{$R_l(b,c)$}&\textbf{$R_u(b,c)$}&\textbf{$R_l^*(b,c,0.9)$} \\ \hline
		0.0 & 0& 0.4156...& 0.6988...& - \\ \hline
		0.3 & 0.2301... & 0.3447... &0.4431...& - \\ \hline
		0.5 & 0.3878... & 0.2991... &0.3731...& 0.2798... \\ \hline
		0.7 & 0.5541... & 0.2477...&0.2974...& 0.1583... \\ \hline
		0.9 & 0.7446... & 0.1681... &0.2039...& 0.0501... \\ \hline
	\end{tabular}
\end{table}

\begin{table}[!ht]
	\centering
	\caption{Calculation results for $c = 0.01$ }
	\begin{tabular}{|c|c|c|c|c|}
		\hline
		\textbf{$b$} & \textbf{$a$} & \textbf{$R_l(b,c)$}&\textbf{$R_u(b,c)$}&\textbf{$R_l^*(b,c,0.9)$}\\ \hline
		0.0 & 0 & 0.4853...&0.9519...& -\\ \hline
		0.3 & 0.2858... & 0.4179... &0.6003...& - \\ \hline
		0.5 & 0.4772... & 0.3792... &0.4772...& 0.4701... \\ \hline
		0.7 & 0.6703... & 0.3405...&0.3888...& 0.3745... \\ \hline
		0.9 & 0.8689... & 0.2830... &0.3043...& 0.2584... \\ \hline
	\end{tabular}
\end{table}
Thus, we see that in most cases, the lower estimate of $R_l(b,c)$ is better than the estimate of $R_l^*(b,c,0.9).$ Nevertheless, for some values of $c,$ close to zero, there are $b,$ for which the alternative estimate turns out to be more effective.

Recall that in \cite{PRW} it was shown that if $R_0(b,c)$ is the supremum of the set of numbers $R,$ such that for all functions $f\in\mathcal{B}_c$ with  $f(z)=\sum_{n\ge 1}a_nz^n,$$\:z\in \mathbb{D}$ and $|f^{\prime}(0)|=b\in [0,1),$ the inequality 
$$(1-r^2)^c\sum_{n\ge 1}n|a_n|r^{n-1}\le 1, \quad r\le R$$
holds,
then $R_0(b,c)\ge\tilde{R_0}(b,c),$
where $\tilde{R_0}(b,c)$ is the root of the equation
\begin{equation*}
	\left(\frac{e}{2c}\right)^c \sum_{n\ge 1} (n + 2c)^c r^n = 1 - b.
\end{equation*}
Moreover, for $c=1, 2, 3$, the authors obtained better estimates of $R_0(b,c)$, namely

(1) $R_0(b,1)\ge \tilde{r_0}(b, 1)$ where $\tilde{r_0}(b,1)$ is the smallest positive root of the equation
$$ (3\sqrt{3} - 3e)r^3 + (4e - 6\sqrt{3} - 2 + 2b)r^2 + (3\sqrt{3} + 4 - 4b)r + 2(b - 1) = 0; $$

(2) $R_0(b,2)\ge \tilde{r_0}(b, 2)$ where $\tilde{r_0}(b,2)$ is the smallest positive root of the equation
\begin{align*}
	 (36e^2 - 108)r^5 - (83e^2 - 324 + 25\sqrt{5})r^4 + (49e^2 + 16(1 - b) - 324 + 75\sqrt{5})r^3 \\+
 (108 - 75\sqrt{5} - 48(1 - b))r^2 + (25\sqrt{5} + 48(1 - b))r - 16(1 - b) = 0; 
 \end{align*}

(3) $R_0(b,3)\ge \tilde{r_0}(b, 3)$ where $\tilde{r_0}(b,3)$  is the smallest positive root of the 7-th degree polynomial equation given by
$$
\begin{aligned}
	&(729e^3 - 2187\sqrt{3})r^7 + (8748\sqrt{3} - 2048 - 2404e^3)r^6 \\
	&+(8192 - 343\sqrt{7} - 13122\sqrt{3} + 2669e^3)r^5 \\
	&+(216(1 - b) + 1372\sqrt{7} - 12288 + 8748\sqrt{3} - 1000e^3)r^4 \\
	&+(8192 - 2187\sqrt{3} - 2058\sqrt{7} - 864(1 - b))r^3 + (1296(1 - b) + 1372\sqrt{7} - 2048)r^2 \\
	&-(864(1 - b) + 343\sqrt{7})r + 216(1 - b) = 0.
\end{aligned}
$$
Using the same method as in Theorem \ref{R_B(a,c)}, we obtain improved estimates for $R_0(b,c):$
\begin{30.00}
	Let $c>0$ and $a\in [0,r_1).$ Then 
	$$R_0(\phi_1(a),c)\ge R_0^{**}(\phi_1(a),c),$$ where 
	$R_0^{**}(\phi_1(a),c)$ is the root of the equation
	$$(1 - r^2)^c \bigg( \phi_1(a) + 2\phi_2(a) \sum_{n \geq 2} g_a^{2-n}(r_1) r^{n-1} \bigg) =1.$$
	
\end{30.00}

We denote $R^{*}(b,c)=\tilde{R_0}(b,c)$ if $c\neq1,2,3$ and $R^*(b,c)=\tilde{r_0}(b,c)$ if $c=1,2,3.$ We compare the values of $R^*(b,c)$ and $R^{**}(b,c)$ for different $c>0$ and $0\le b<1$:
 
\begin{table}[!ht]
	\centering
\caption{The results of calculating the values $R^*(b,c)$ and $R^{**}(b,c)$ for $c = 3$ and different $b$}
	\begin{tabular}{|c|c|c|c|}
		\hline
		\textbf{$b$} & \textbf{$a$} & \textbf{$R^*(b,c)$} & \textbf{$R^{**}(b,c)$} \\ \hline
		0 & 0 & 0.1538... & 0.1524...   \\ \hline
		0.3 & 0.0725... & 0.1208... & 0.1169... \\ \hline
		0.5 & 0.1247... & 0.0938... & 0.0949... \\ \hline
		0.7 & 0.1849... & 0.0620... & 0.0717... \\ \hline
		0.9 & 0.2678... & 0.0226... & 0.0415... \\ \hline
	\end{tabular}
\end{table}

\newpage
\begin{table}[!ht]
	\centering
	\caption{The results of calculating the values $R^*(b,c)$ and $R^{**}(b,c)$ for $c = 2$ and different $b$}
	\begin{tabular}{|c|c|c|c|}
		\hline
		\textbf{$b$} & \textbf{$a$} & \textbf{$R^*(b,c)$} & \textbf{$R^{**}(b,c)$} \\ \hline
		0 & 0 & 0.1778... & 0.1817...   \\ \hline
		0.3 & 0.0871... & 0.1403... & 0.1400... \\ \hline
		0.5 &  0.1497... & 0.1098... & 0.1140... \\ \hline
		0.7 & 0.2215...  & 0.0727... & 0.0865... \\ \hline
		0.9 & 0.3194... & 0.0270... & 0.0504... \\ \hline
	\end{tabular}
\end{table}

\begin{table}[!ht]
	\centering
	\caption{The results of calculating the values $R^*(b,c)$ and $R^{**}(b,c)$ for $c = 1$ and different $b$}
	\begin{tabular}{|c|c|c|c|}
		\hline
		\textbf{$b$} & \textbf{$a$} & \textbf{$R^*(b,c)$} & \textbf{$R^{**}(b,c)$} \\ \hline
		0 & 0 & 0.2301... & 0.2391...   \\ \hline
		0.3 & 0.0725... & 0.1810... & 0.1864... \\ \hline
		0.5 & 0.2005... & 0.1415... & 0.1531... \\ \hline
		0.7 & 0.2951... & 0.0943... & 0.1173... \\ \hline
		0.9 & 0.4210... & 0.0356... & 0.0695... \\ \hline
	\end{tabular}
\end{table}

We see that in many of the cases we examined, our new estimate proves to be more effective.

\vspace{4mm}

\bmhead{Acknowledgements} 
 The results of Section \ref{secCoeff} were obtained with the support of the Russian Science Foundation projects 
N 23-11-00153-П.
The results of Sections \ref{sectionSP} and \ref{secProof} were supported by Ministry of Science and Higher
 Education of the Russian Federation (agreement N 075-15-2025-631).
 Sections \ref{secEstim}, \ref{secAlt} and \ref{seccompute} are supported by PJSC «Gazprom Neft», aggr. \text{ ГПН-26/03000/00502/Р.}

\renewcommand{\refname}{References}

\end{document}